\documentclass[11pt,letterpaper]{article}
\usepackage[margin=1in]{geometry}
\usepackage[T1]{fontenc}
\usepackage{lmodern}
\usepackage{microtype}
\usepackage{amsmath,amssymb,amsthm}
\usepackage{graphicx,xcolor,tikz}
\usepackage{booktabs,placeins}
\usetikzlibrary{arrows.meta}
\definecolor{ink}{HTML}{16334B}
\definecolor{tealblue}{HTML}{006F73}
\definecolor{ochre}{HTML}{A64219}
\usepackage[numbers,sort&compress]{natbib}

\usepackage{hyperref}
\hypersetup{
  pdftitle={The Expected Number of 2-Optimal Tours with Independent Uniform Edge Costs},
  pdfauthor={Xiayang Li},
  pdfkeywords={traveling salesman problem, 2-opt, local optima, random edge costs, asymptotic enumeration},
  colorlinks=true,linkcolor=ink,citecolor=tealblue,urlcolor=tealblue
}

\newtheorem{theorem}{Theorem}
\newtheorem{lemma}{Lemma}
\newtheorem{proposition}{Proposition}
\newtheorem{corollary}{Corollary}

\newcommand{\E}{\mathbb E}
\newcommand{\Prob}{\mathbb P}
\newcommand{\Ind}{\mathbf 1}
\newcommand{\Var}{\operatorname{Var}}
\newcommand{\cC}{\mathcal C}
\newcommand{\cO}{\mathcal O}
\newcommand{\dd}{\,\mathrm d}

\title{\bfseries The Expected Number of 2-Optimal Tours\\
with Independent Uniform Edge Costs}

\author{Xiayang Li\\[.45em]
{\small State Key Laboratory of Mathematical Sciences}\\
{\small Academy of Mathematics and Systems Science, Chinese Academy of Sciences}\\
{\small Beijing 100190, China}\\[.25em]
{\small School of Mathematical Sciences, University of Chinese Academy of Sciences}\\
{\small Beijing 100049, China}\\[.25em]
{\small\href{mailto:lixiayang@amss.ac.cn}{lixiayang@amss.ac.cn}}}

\date{}

\begin{document}
\maketitle

\begin{abstract}
Give the edges of the complete graph on $n$ vertices independent
uniform costs on $[0,1]$. A Hamiltonian cycle is 2-optimal if no
exchange of two of its edges lowers its cost. We determine the
asymptotic behavior of the expected number $\E N_n$ of 2-optimal
cycles. With $K\approx1.34418$, $b\approx0.35063$ and
$\gamma\approx0.59758698$,
\[
 \E N_n\sim K n^{-3/4}\sqrt{n!}\,\gamma^n e^{b\sqrt n}.
\]
A short argument using only the Cauchy--Schwarz inequality and a
one-dimensional integral already gives $\E N_n\le 0.85^n\sqrt{n!}$
for all large $n$. This proves Conjecture~17 of Manthey and van Rhijn~\cite{MvR}.
For the sharp asymptotics we condition on the edge costs of a fixed
cycle. The remaining exchange tests are then arranged in cycles, with
dependence only between neighbors. Neighboring tests share a chord,
and this overlap accounts for the positive $\sqrt n$ term in the
exponent. We also prove a central limit theorem for the cost of a
fixed cycle conditional on its being 2-optimal. The exponential rate
$\gamma$ is the same for all independent, identically distributed
nonnegative costs whose distribution function satisfies $F(t)\sim ct$
as $t\downarrow0$, where $0<c<\infty$.
\end{abstract}

{\small
\par}

\section{Introduction}\label{sec:intro}

The 2-opt heuristic~\cite{Croes} improves a traveling salesman tour
one exchange at a time. An exchange removes two nonadjacent edges and
reconnects the two remaining paths into a new tour. The heuristic can
stop only at a tour for which no exchange lowers the cost. How many
such stopping points does a random instance have?

We study this question when the edges of the undirected complete graph
$K_n$ have independent costs, each uniform on $[0,1]$. A tour is a
Hamiltonian cycle, identified up to rotation and reversal, and its
cost is the sum of its edge costs. We call a tour \emph{2-optimal} if
no two-edge exchange strictly lowers its cost, and write $N_n$ for the
number of 2-optimal tours. Ties between distinct tours have
probability zero.

Manthey and van Rhijn~\cite[Theorems~2 and~3]{MvR} proved that counting
2-optimal tours exactly is $\#\mathrm P$-complete even on complete
graphs, and that $\E N_n=O(1.2098^n\sqrt{n!})$ when $n=2^k+1$. Their
Conjecture~17 states that $\E N_n=O(\sqrt{n!})$ for all $n$. Numerical
evidence led them to suggest further that the mean count decreases
exponentially relative to $\sqrt{n!}$. They also described a polytope
whose volume is the probability that a fixed tour is
2-optimal~\cite[Sections~4.4 and~5]{MvR}. We prove the conjecture and
determine the sharp asymptotics of both this volume and the mean count.

\subsection{Main result}

We first define the constants in the answer. For the exponential rate, put
\begin{equation}\label{eq:A}
 I(u)=\int_0^\infty e^{-y^2/2-uy}\dd y,\qquad
 A(u)=e^{u^2/2}I(u),\qquad
 \gamma=e^{-1/2}\min_{u\ge0} A(u),
\end{equation}
and write $\lambda$ for the minimizer. Let $Y$ have density
\begin{equation}\label{eq:law}
 \nu(y)=\frac{e^{-y^2/2-\lambda y}}{I(\lambda)}\,\Ind_{\{y\ge0\}},
\end{equation}
and let $S$ have the law of the sum of two independent copies of $Y$.
The coefficient of $\sqrt n$ is
\begin{equation}\label{eq:b}
 b=\frac12\int_0^\infty \big(\E[(S-a)_+]\big)^2\dd a ,
 \qquad z_+=\max(z,0).
\end{equation}
This integral is positive, and it is finite because $S$ has a Gaussian
tail.

\begin{theorem}[Sharp asymptotics]\label{th:main}
Let $P_n$ be the probability that a fixed tour is 2-optimal. As
$n\to\infty$ through all integers,
\begin{align}
 P_n&\sim K_0\,n^{-n/2}A(\lambda)^n e^{b\sqrt n},\label{eq:prob}\\
 \E N_n&\sim K\,n^{-3/4}\sqrt{n!}\,\gamma^n e^{b\sqrt n},
 \qquad K=\frac{(2\pi)^{1/4}}{2}K_0.\label{eq:main}
\end{align}
The constant $K_0\in(0,\infty)$ is given in~\eqref{eq:K}. In particular,
\[
 \lim_{n\to\infty}\left(\frac{\E N_n}{\sqrt{n!}}\right)^{1/n}
 =\gamma\approx0.59758698 .
\]
\end{theorem}

Numerical integration in Section~\ref{sec:numbers} gives
\[
 b\approx0.35062859,\qquad K_0\approx1.69801852,\qquad K\approx1.34417989.
\]
The decrease suggested in~\cite{MvR} therefore holds on the exponential
scale. The ratio $\E N_n/\sqrt{n!}$ itself behaves differently from a
pure exponential. For every $c>\gamma$ the mean count is
$o(c^n\sqrt{n!})$, whereas $\E N_n/(\gamma^n\sqrt{n!})\to\infty$
because $b>0$. Even with the exact rate, a purely exponential
approximation would miss a growing factor.

\paragraph{Computing the rate.}
Under the density proportional to $e^{-y^2/2-uy}$ on $y\ge0$, let
$m(u)$ and $v(u)$ denote the mean and variance. Then
$(\log A)'=u-m(u)$ and $(\log A)''=1+v(u)>0$. The derivative is
negative at zero, and it is eventually positive because $m(u)$ is
decreasing. Integration by parts gives $m(u)=I(u)^{-1}-u$. Hence the
minimizer is unique and satisfies
\begin{equation}\label{eq:lambda}
 \E Y=\lambda,\qquad 2\lambda I(\lambda)=1.
\end{equation}
To make the computation reproducible, we complete the square and obtain
\[
 I(u)=e^{u^2/2}\left(\sqrt{\pi/2}-
 \sum_{j=0}^\infty\frac{(-1)^j u^{2j+1}}{2^j j!(2j+1)}\right).
\]
On $[0,1]$ the remainder of this alternating series is bounded by the
first omitted term. Bisection of~\eqref{eq:lambda} gives
$\lambda\approx0.61200318$. All decimal values here and in
Theorem~\ref{th:main} are rounded.

\subsection{Outline of the proof}

Section~\ref{sec:short} proves the conjecture by a direct bound. The
sharper result requires us to track how the exchange tests depend on
one another. Once the costs of the tour edges are fixed, the tests form
cycles in which each test shares a chord with its two neighbors. The
relevant tour edges have costs of order $n^{-1/2}$. At this scale a
single exchange improves the tour with probability of order $n^{-1}$,
and two consecutive exchanges both do so with probability of order
$n^{-3/2}$. There are order $n^2$ terms of each type. They contribute
terms of order $n$ and $\sqrt n$, respectively, to the logarithm of the
conditional probability. Section~\ref{sec:cycles} makes this expansion
precise.

Section~\ref{sec:tilt} shows that tour costs of this size dominate the
integral, which justifies truncating it. Section~\ref{sec:limit}
computes the remaining constant. Section~\ref{sec:cost} derives the law
of the tour cost conditional on 2-optimality. Section~\ref{sec:general}
extends the exponential rate to other cost distributions by comparing
their lower quantiles. Section~\ref{sec:numbers} evaluates the constants
and compares the asymptotic formula with estimates at finite $n$.

\section{A short proof of the conjecture}\label{sec:short}

Index the vertices of a fixed tour by $\mathbb Z/n\mathbb Z$ and write
$x_i$ for the cost of $\{i,i+1\}$. Let $\cC$ be the set of the
$n(n-3)/2$ chords, that is, the unordered pairs $e=\{i,j\}$ with
$j\notin\{i-1,i,i+1\}$. Put $\sigma e=\{i+1,j+1\}$ and let $U_e$ be the
cost of chord $e$. Removing the tour edges at indices $i,j$ leaves one
path from $i+1$ to $j$ and another from $j+1$ to $i$. The only new way
to reconnect them into a single cycle uses the chords $e$ and
$\sigma e$. The exchange therefore improves the tour exactly on the
event
\[
 B_e=\{U_e+U_{\sigma e}<x_i+x_j\}.
\]
We refer to the comparison that defines $B_e$ as the \emph{test} at $e$.

Conditional on $x=(x_i)$, the $U_e$ remain independent uniform
variables. Let $P(x)$ be the conditional probability that no $B_e$
occurs. Then
\begin{equation}\label{eq:count}
 P_n=\int_{[0,1]^n} P(x)\dd x,\qquad
 \E N_n=\frac{(n-1)!}{2}P_n.
\end{equation}
The inequalities that define this integral are those of the polytope
in~\cite[Section~4.4]{MvR}.

\begin{proposition}[Exponential bound]\label{pr:short}
For all $u\ge0$,
\[
 \limsup_{n\to\infty}\left(\frac{\E N_n}{\sqrt{n!}}\right)^{1/n}
 \le\sqrt{2/e}\,A(u).
\]
At $u=3/5$ this upper bound is strictly below $0.85$.
\end{proposition}

\begin{proof}
Each chord cost $U_e$ occurs in exactly two tests, those at $e$ and
$\sigma^{-1}e$. Manthey and van Rhijn~\cite{MvR} select a subfamily of
tests with disjoint chords. We instead keep every test and give it
weight $1/2$. The corresponding case of Finner's
inequality~\cite{Finner} reads
\[
 P(x)\le\prod_{e\in\cC}\Prob(B_e^c\mid x)^{1/2}.
\]
To see this directly, integrate the product of indicators one chord at
a time and apply the Cauchy--Schwarz inequality to the two factors that
contain it. Each factor is replaced by its partial $L^2$ norm in that
variable, and successive partial $L^2$ norms give the full norm.

For two independent uniform variables, the probability that their sum
exceeds $s$ is at most $e^{-s^2/2}$ for $0\le s\le2$. On $[0,1]$ this
follows from $1-s^2/2\le e^{-s^2/2}$. On $[1,2)$ the logarithmic
derivative of the survival function $(2-s)^2/2$ is $-2/(2-s)\le-s$.
Thus $\log P(x)\le-\frac14\sum_{\{i,j\}\in\cC}(x_i+x_j)^2$. Put
$Q(x)=(n\sum_i x_i^2+(\sum_i x_i)^2)/2$. Removing the adjacent pairs
from the sum over all unordered pairs gives
\begin{equation}\label{eq:Q}
 \frac12\sum_{\{i,j\}\in\cC}(x_i+x_j)^2
 = Q(x)-\sum_i x_i^2-\frac12\sum_i(x_i+x_{i+1})^2
 \ge (1-6/n)Q(x).
\end{equation}
For $n>6$ put $c_n=(1-6/n)/2$, so that $P(x)\le e^{-c_nQ(x)}$.
Substitute $y_i=\sqrt{nc_n}\,x_i$, extend the integral to the positive
orthant, and apply
\[
 \frac{(\sum_i y_i)^2}{2n}\ge u\sum_i y_i-nu^2/2.
\]
The integral now factors, giving $P_n\le(nc_n)^{-n/2}A(u)^n$. Stirling's
formula in~\eqref{eq:count} proves the first assertion.

For the second assertion we use only rational bounds. Take $u=3/5$. The
integral of $e^{-z^2/2}$ from $0$ to $u$ is at least $u-u^3/6=0.564$.
Since $\pi<22/7$ and $e^{-v}\le1-v+v^2/2$ for $v\ge0$,
\[
 \sqrt{2/e}\,A(3/5)
 \le\sqrt2\,e^{-7/50}\big(\sqrt{\pi/2}-0.564\big)
 <1.415\cdot0.8698\cdot(1.254-0.564)<0.85.
 \qedhere
\]
\end{proof}

Optimizing over $u$ in this argument gives the bound
$\sqrt2\,\gamma\approx0.845116$. The next sections recover the factor
$\sqrt2$ lost in the Cauchy--Schwarz step.

\section{The contribution of consecutive improvements}\label{sec:cycles}

For the rest of the proof take $n\ge8$ and work conditionally on $x$.
We first describe which tests share a chord. The orbits of $\sigma$ on
$\cC$ have length $n$, except that for even $n$ the diametrically
opposite pairs form an orbit of length $n/2$. Indeed, a nonidentity
translation that fixes an unordered pair must interchange its endpoints.
Every orbit therefore has length at least four. Distinct orbits use
disjoint sets of chord variables. Within one orbit, each test shares a
chord only with its two immediate neighbors.

For nonnegative $s,t,u$ put
\begin{align*}
 p(s)&=s^2/2,\qquad
 h(s,t)=\int_0^\infty(s-a)_+(t-a)_+\dd a,\\
 k(s,t,u)&=\int_{\substack{a,b'\ge0\\a+b'\le t}}
              (s-a)_+(u-b')_+\dd a\dd b'.
\end{align*}
These functions are homogeneous of degrees two, three and four,
respectively. Write $s_e=x_i+x_j$ for $e=\{i,j\}$, and set
\[
 p_e=p(s_e),\qquad h_e=h(s_e,s_{\sigma e}),\qquad
 k_e=k(s_e,s_{\sigma e},s_{\sigma^2e}).
\]
When the thresholds $s_e$ are at most one, these are the probabilities
that one, two and three consecutive improvement events occur, starting
at $e$. For two tests, conditioning on their shared chord gives the
integrand of $h$. For three tests, the two interior chords must
themselves satisfy the middle inequality, which gives the triangular
domain of integration in $k$.

\begin{lemma}[Expansion of the avoidance probability]\label{lem:series}
If $0\le s_e\le\eta\le1/4$ for every chord, then
\begin{align}
 \log P(x)&\le -\sum_e p_e+\sum_e h_e,\label{eq:up}\\
 \log P(x)&= -\sum_e p_e+\sum_e h_e
 -\sum_e\big(k_e+p_ep_{\sigma e}+p_e^2/2\big)
 +O(n^2\eta^5+n\eta^3).\label{eq:series}
\end{align}
The sums are over $\cC$, and the error bound is uniform in $x,n,\eta$.
\end{lemma}

\begin{proof}
\emph{A bound for any order of the tests.}
Under a product measure, an increasing event and a decreasing event have
nonpositive covariance. In one variable, take an independent copy and
multiply the two differences of indicators. The product is nonpositive,
and its mean is twice the covariance. In higher dimensions, condition on
one variable and use induction together with the monotonicity of
conditional means.

Now order the tests arbitrarily and fix $e$. Let $G$ be the event that
all preceding nonneighbors of $e$ are avoided, and let $H$ be the event
that its preceding neighbors are avoided. The event $B_e$ is independent
of $G$. For each preceding neighbor $f$, the event $B_e\cap B_f$ is
decreasing, whereas $G$ is increasing. A union bound and the covariance
inequality give
\begin{equation}\label{eq:cond}
 p_e-\sum_f\Prob(B_e\cap B_f\mid x)
 \le \Prob(B_e\cap H\mid G,x)
 \le \Prob(B_e\mid G,H,x)
 \le p_e ,
\end{equation}
where the sum is over preceding neighbors. The last inequality holds
because $G\cap H$ is increasing. All avoidance events have positive
probability, as one sees by taking every chord cost above $\eta$. Sum
the logarithms of the successive avoidance probabilities and use
$\log(1-a)\le-a$. Each adjacent pair enters once, which
proves~\eqref{eq:up}.

\emph{Expansion on a path.}
Omit one test from each orbit and keep the remaining tests in their
order along the resulting path. Within a path, relabel the tests
$1,\ldots,m$. Let $F_i$ be the probability that the first $i$ events are
avoided, with $F_{-1}=F_0=1$, and let $a_{i,j}$ be the probability that
the $j$ consecutive events ending at $i$ all occur. Inclusion--exclusion
gives
\[
 F_i=F_{i-1}+\sum_{j=1}^i(-1)^j a_{i,j}F_{i-j-1}.
\]
Indeed, group the terms that involve test $i$ by the length $j$ of their
final consecutive run. Test $i-j$ is absent from such a term, so all
earlier selected tests use chord variables disjoint from those of the
run. Each of the $j+1$ chords in the run must have cost at most $\eta$,
and hence $a_{i,j}\le\eta^{j+1}$.

Set $L_i=F_i/F_{i-1}$ for $i\ge1$ and $L_0=1$. By~\eqref{eq:cond},
$1-p_i\le L_i\le1$. Dividing the recurrence by $F_{i-1}$ puts the
denominator $L_{i-1}\cdots L_{i-j}$ in the $j$th term. The terms with
$j\ge4$ are bounded in absolute sum by
\[
 \sum_{j\ge4}\eta^{j+1}(1-\eta^2/2)^{-j}=O(\eta^5).
\]
A first pass gives $L_i=1-p_i+O(\eta^3)$ uniformly. Hence the $j=1$ term
contributes $-p_i-p_ip_{i-1}+O(\eta^5)$. In the terms $j=2,3$ the
denominators may be replaced by one at a cost of $O(\eta^5)$, giving
\[
 L_i=1-p_i+h_{i-1}-k_{i-2}-p_ip_{i-1}+O(\eta^5)
\]
with missing terms equal to zero. Taking logarithms adds
$-p_i^2/2+O(\eta^5)$.

\emph{Closing the cycles.}
Reintroduce the omitted tests last. By~\eqref{eq:cond} each contributes
$-p_e+O(\eta^3)$ to the logarithm of the probability, since any two
neighboring events occur together with probability at most $\eta^3$. Only
a bounded number of terms in each cyclic sum touch the cut, so the
omitted terms of degrees three and four are also $O(\eta^3)$ per orbit.
There are at most $n$ orbits and fewer than $n^2$ tests on the paths.
This proves~\eqref{eq:series}.
\end{proof}

\section{The dominant range of tour costs}\label{sec:tilt}

We now integrate the expansion over the tour costs. Set
$y_i=\sqrt n\,x_i$ and $T_e=y_i+y_j$ for $e=\{i,j\}$, and define the
four statistics
\begin{align*}
 G_n&=n^{-1/2}\sum_i(y_i-\lambda),\\
 D_n&=n^{-1}\sum_i y_i^2+(2n)^{-1}\sum_i(y_i+y_{i+1})^2,\\
 J_n&=n^{-3/2}\sum_e h(T_e,T_{\sigma e}),\\
 W_n&=n^{-2}\sum_e\left[k(T_e,T_{\sigma e},T_{\sigma^2e})
                +p(T_e)p(T_{\sigma e})+\tfrac12p(T_e)^2\right].
\end{align*}
By~\eqref{eq:Q} the quadratic part of~\eqref{eq:series} has the exact
form
\begin{equation}\label{eq:quad}
 -\sum_e p_e=-\tfrac12\sum_i y_i^2-\lambda\sum_i y_i+
                    n\lambda^2/2-G_n^2/2+D_n .
\end{equation}
The linear tilt is chosen so that $G_n$ is centered when the $y_i$ are
independent with law~\eqref{eq:law}. We use $\nu$ for this law as well as
for its density. Write
\[
 M_n=6\sqrt{\log n},\qquad E_n=\{\max_i y_i\le M_n\},\qquad
 R_n=n^{-n/2}A(\lambda)^n e^{b\sqrt n}.
\]
For a set $E$ of rescaled vectors write
$P_n(E)=\int_{[0,1]^n}\Ind_{\{\sqrt n\,x\in E\}}P(x)\dd x$.

On $E_n$ take $\eta=2M_n/\sqrt n$ in Lemma~\ref{lem:series}. The error
in~\eqref{eq:series} is then $O((M_n^5+M_n^3)/\sqrt n)=o(1)$ uniformly.
Therefore
\begin{align}
 \frac{P_n(E_n)}{R_n}
    &=(1+o(1))\E_{\nu^{\otimes n}}[\Ind_{E_n}\exp(V_n)],\label{eq:expect}\\
 V_n&=D_n-G_n^2/2+J_n-b\sqrt n-W_n.\notag
\end{align}
Here $n^{-n/2}$ is the Jacobian, the factors $A(\lambda)^n$ come
from~\eqref{eq:quad}, and $J_n,W_n$ appear by homogeneity. It remains to
bound the contribution of $E_n^c$ and to show that $e^{V_n}$ is uniformly
integrable on $E_n$.

\subsection{Capping large tour costs}

Lemma~\ref{lem:series} requires small thresholds. To meet this
requirement on the whole domain of integration, we lower every large
tour cost to a fixed cap. This can only increase the probability of local
optimality, so it gives an upper bound on the contribution of $E_n^c$.

For fixed $0<\tau\le10^{-4}$, set $a_n=\tau\sqrt n$ and write
\[
 P_n^{[\tau]}(E)=\int_{[0,1]^n}\Ind_{\{\sqrt n\,x\in E\}}
            P(x\wedge\tau)\dd x,
\]
where the minimum is taken coordinatewise. The map $y\mapsto y\wedge a_n$
sends Lebesgue measure on $[0,\sqrt n]$ to
\[
 \mu_n(\mathrm dy)=\Ind_{[0,a_n)}(y)\dd y+(\sqrt n-a_n)\delta_{a_n}(\mathrm dy).
\]
The cap thus creates an atom at $a_n$. Tilt this measure as
in~\eqref{eq:law} by writing
$I_n=\int e^{-y^2/2-\lambda y}\mu_n(\mathrm dy)$ and
$\nu_n(\mathrm dy)=I_n^{-1}e^{-y^2/2-\lambda y}\mu_n(\mathrm dy)$.

\begin{lemma}[Capped product law]\label{lem:cap}
For some $c>0$ depending on $\tau$ we have $I_n=I(\lambda)+O(e^{-cn})$
and $\sup_n\E_{\nu_n} e^{Y^2/3}<\infty$. For all large $n$,
\begin{align}
 \nu_n^{\otimes n}(E_n^c)&\le C n^{-11},\label{eq:capcomplement}\\
 \frac{P_n^{[\tau]}(E_n^c)}{R_n}
 &\le \left(\frac{I_n}{I(\lambda)}\right)^n
       \E_{\nu_n^{\otimes n}}\!\left[\Ind_{E_n^c}
                 e^{D_n+J_n-b\sqrt n}\right].\label{eq:cap}
\end{align}
\end{lemma}

\begin{proof}
The change in the normalizer is bounded by a Gaussian tail beyond $a_n$
and an atom of tilted mass at most $\sqrt n\,e^{-a_n^2/2}$. The same
argument works with any fixed polynomial weight, after decreasing $c$ if
necessary. With weight $e^{y^2/3}$ the unnormalized atom contributes at
most $\sqrt n\,e^{-a_n^2/6}$, and the continuous part has a bounded
integral. A union bound then gives~\eqref{eq:capcomplement}, since
$ne^{-M_n^2/3}=n^{-11}$.

For large $n$ we have $a_n>M_n$, so capping preserves the indicator of
$E_n^c$. After the substitution $y_i=\sqrt n\,x_i$, integration over the
capped vector gives a factor $n^{-n/2}$ and uses the product measure
$\mu_n^{\otimes n}$. Every threshold for this vector is at most $2\tau$.
Apply~\eqref{eq:up} and~\eqref{eq:quad}, and discard $-G_n^2/2$. The
one-coordinate factors in the resulting integral give $I_n^n$ and the
stated tilted law. Dividing by $R_n$ yields~\eqref{eq:cap}.
\end{proof}

\subsection{Controlling the cubic term}

The expectation of $J_n$ grows like $\sqrt n$. We need the exponential
moment of its centered version to remain bounded, even though the
summands overlap. This is where the upper limit on $\tau$ is used.

\begin{lemma}[Overlapping terms]\label{lem:colors}
Under $\nu_n^{\otimes n}$,
\[
 \E J_n=b\sqrt n+O(n^{-1/2}),\qquad
 \sup_{n\ge8}\E e^{4(J_n-\E J_n)}<\infty .
\]
\end{lemma}

\begin{proof}
Put $H_e=h(T_e,T_{\sigma e})$. Each summand uses four distinct
coordinates. Under the original law $\nu^{\otimes n}$ its expectation is
therefore $\E h(S_1,S_2)=2b$ for independent copies $S_1,S_2$ of $S$,
by~\eqref{eq:b} and Tonelli's theorem. The capped law changes this value
only by an exponentially small amount. Indeed, the two densities on
$[0,a_n)^4$ differ by a constant factor $1+O(e^{-cn})$. Larger arguments
contribute an exponentially small amount under either law, by polynomial
growth and Lemma~\ref{lem:cap}. The first assertion follows from
$|\cC|=n(n-3)/2$.

For the second, join two summands if their coordinate sets intersect.
Each coordinate occurs in at most $2(n-3)$ summands, so this graph has
maximum degree less than $8n$. Greedy coloring gives $m=8n$ classes
$\cC_j$ of independent terms, where some classes may be empty. Set
$t=4mn^{-3/2}$ and $B_j=\sum_{e\in\cC_j}(H_e-\E H_e)$. H\"older's
inequality across classes, followed by independence within each class,
gives
\[
 \log\E e^{4(J_n-\E J_n)}
 \le\frac1m\sum_{j=1}^m\log\E e^{tB_j}
 =\frac1m\sum_e\log\E e^{t(H_e-\E H_e)} .
\]
Let $I_e$ be the set of the four coordinates used by $H_e$. The bound
$h(s,u)\le(s+u)^3$ gives $H_e\le16\sum_{j\in I_e}y_j^3$. Since
$y_j\le\tau\sqrt n$,
\[
 tH_e\le512\tau\sum_{j\in I_e}y_j^2 .
\]
The strict inequality $512\tau<1/3$ leaves room to absorb the polynomial
$H_e^2$ into the exponential moment of Lemma~\ref{lem:cap}. Thus
$\E[H_e^2e^{tH_e}]\le C$, and Taylor's inequality gives
$\log\E e^{tH_e}\le t\E H_e+Ct^2$. The bound follows since
$n^2t^2/m=O(1)$.
\end{proof}

\subsection{Discarding large tour costs}

\begin{lemma}[Second moments and the discarded integral]\label{lem:tails}
For every fixed $0<\tau\le10^{-4}$,
\[
 P_n(E_n^c)\le P_n^{[\tau]}(E_n^c)=O(n^{-11/2}R_n),
 \qquad \sup_{n\ge8}\E_{\nu^{\otimes n}}[\Ind_{E_n}e^{2V_n}]<\infty .
\]
\end{lemma}

\begin{proof}
Under $\nu_n^{\otimes n}$ we have $D_n\le3\sum_i y_i^2/n$. For $n\ge36$,
\[
 \E e^{4D_n}\le\left(\E_{\nu_n} e^{12Y^2/n}\right)^n
 \le\left(\E_{\nu_n} e^{Y^2/3}\right)^{36}.
\]
The Cauchy--Schwarz inequality and Lemmas~\ref{lem:cap}
and~\ref{lem:colors} now give
$\E_{\nu_n^{\otimes n}} e^{2(D_n+J_n-b\sqrt n)}=O(1)$. Apply the
Cauchy--Schwarz inequality once more, this time in~\eqref{eq:cap}.
Together with~\eqref{eq:capcomplement} and $(I_n/I(\lambda))^n\to1$,
this gives the first assertion. For large $n$, the density of
$\nu^{\otimes n}$ relative to $\nu_n^{\otimes n}$ on $E_n$ is this same
factor. Dropping the two nonpositive terms $-G_n^2/2$ and $-W_n$ in
$V_n$ proves the second assertion.
\end{proof}

\section{The constant in the asymptotic formula}\label{sec:limit}

It remains to find the limit of the expectation in~\eqref{eq:expect}.
Let $S_1,S_2,S_3$ be independent copies of $S$. Let
$(Y_i)_{i\in\mathbb Z}$ be independent with law $\nu$, and independent of
those copies. Define
\begin{align*}
 D&=\E Y^2+\tfrac12\E S_1^2,\\
 W&=\tfrac12\E\left[k(S_1,S_2,S_3)+p(S_1)p(S_2)+p(S_1)^2/2\right],\\
 g(a,c)&=\E h(a+Y_1,c+Y_2)-2b,\\
 Z_i&=(Y_i-\lambda,\ g(Y_i,Y_{i+1}))^\top .
\end{align*}
Write $(G,H)$ for a centered Gaussian pair with covariance matrix
\[
 \Sigma=\sum_{j=-1}^1\E[Z_0 Z_j^\top].
\]
This is the limiting covariance matrix of $n^{-1/2}\sum_{i=1}^n Z_i$,
because centered vectors more than one index apart are independent. With
$v=\Sigma_{11}$, $a=\Sigma_{12}$ and $w=\Sigma_{22}$ put
\begin{equation}\label{eq:K}
 K_0=e^{D-W}\E e^{H-G^2/2}
 =\frac{\exp\{D-W+w/2-a^2/(2(1+v))\}}{\sqrt{1+v}} .
\end{equation}
To obtain the second expression, tilt the Gaussian law by $e^{H-w/2}$.
This shifts the mean of $G$ to $a$ and leaves its variance $v$ unchanged.
In particular $0<K_0<\infty$. These formulas also hold if $\Sigma$ is
singular.

\begin{proof}[Proof of Theorem~\ref{th:main}]
Under $\nu^{\otimes n}$ use $y_i=Y_i$ for $1\le i\le n$, with cyclic
indexing inside each statistic.

\emph{The terms with deterministic limits.}
We have $D_n\to D$ and $W_n\to W$ in $L^2$. For $D_n$ this follows from
the bounded range of dependence and finite fourth moments. For $W_n$, all
but $O(n)$ chords have six distinct indices in the three consecutive
sums, since a repetition requires the endpoints to be within two cyclic
positions. The exceptional terms have uniformly bounded moments, so they
change the mean by $O(n^{-1})$. Each unscaled term has bounded second
moment and shares coordinates with only $O(n)$ others. Thus
$\Var W_n=O(n^{-1})$.

\emph{Projection of the cubic term.}
The fluctuations of $J_n$ survive in the limit. We give the projection
argument in detail because the consecutive blocks overlap. Set
$X_i=(Y_i,Y_{i+1})$ with cyclic indexing and
$f((s,t),(s',t'))=h(s+s',t+t')$. For every chord $\{i,j\}$ the blocks
$X_i,X_j$ are independent. The two-variable decomposition of
Hoeffding~\cite{Hoeffding} gives
\begin{equation}\label{eq:projection}
 f(X_i,X_j)=2b+g(X_i)+g(X_j)+L_{ij},
 \qquad \E[L_{ij}\mid X_i]=\E[L_{ij}\mid X_j]=0 ,
\end{equation}
where $g(X_i)$ denotes evaluation at the two coordinates of $X_i$.

We claim that the sum of the $L_{ij}$ over chords has variance $O(n^2)$.
Consider two chords $\{i,j\}$ and $\{k,\ell\}$. Suppose first that one of
the four index occurrences is at cyclic distance at least two from the
other three. Its block is then independent of the other blocks, and
taking the conditional expectation over that block shows that the product
of remainders has mean zero by~\eqref{eq:projection}. Otherwise, connect
any two of the four index occurrences that coincide or are adjacent. This
graph has no isolated vertex and hence at most two components. There are
at most $n^2$ ways to choose one index per component. Within a component
the other indices are at cyclic distance at most three from the chosen
one, so only boundedly many patterns occur, each with bounded product
expectation. This proves the claim.

Each index is incident to $n-3$ chords. Multiplying~\eqref{eq:projection}
by $n^{-3/2}$ and summing therefore gives
\[
 J_n-b\sqrt n=n^{-1/2}\sum_{i=1}^n g(X_i)+o_{L^2}(1).
\]

\emph{The joint limit.}
It follows that $(G_n,J_n-b\sqrt n)$ converges in distribution to $(G,H)$.
For completeness, we give the argument. Replacing the cyclic block at $n$
by the ordinary block $(Y_n,Y_{n+1})$ costs $O(n^{-1/2})$ in $L^2$ after
normalization. Split the resulting sequence of $Z_i$ into blocks of
length $\lfloor n^{1/4}\rfloor$ separated by one omitted index. The
omitted terms and any final incomplete block have total variance $o(n)$,
and the retained blocks are independent. Every scalar projection of a
block sum of length $l$ has fourth moment $O(l^2)$, as one sees by
splitting the sum into even and odd indices, each an independent family.
The sum of fourth moments divided by $n^2$ is $O(n^{-3/4})$. The Lyapunov
central limit theorem applies in each direction with positive limiting
variance. In directions with zero limiting variance, use the second
moment bound.

\emph{Conclusion.}
Together, these limits show that $V_n$ in~\eqref{eq:expect} converges in
distribution to $D-W+H-G^2/2$. Since $\nu^{\otimes n}(E_n)\to1$, Lemma~\ref{lem:tails}
gives uniform integrability of $\Ind_{E_n}e^{V_n}$ and makes the
complementary integral negligible. Consequently $P_n/R_n\to K_0$, which
proves~\eqref{eq:prob}. Finally,
\[
 \frac{(n-1)!}{2}\frac{n^{-n/2}}{\sqrt{n!}}
 =\frac{\sqrt{n!}}{2n\,n^{n/2}}
 \sim\frac{(2\pi)^{1/4}}2\,n^{-3/4}e^{-n/2}.
\]
Combining this with~\eqref{eq:count} gives~\eqref{eq:main}.
\end{proof}

\section{The cost of a 2-optimal tour}\label{sec:cost}

The tilted law~\eqref{eq:law} also describes the tours that contribute to
the mean count. Consider a deterministic tour, denote its random cost by
$L_n=\sum_i x_i$, and condition on the event that this tour is 2-optimal.

\begin{corollary}[Conditional cost]\label{cor:cost}
Under this conditioning, for each bounded continuous function $\varphi$
on $[0,\infty)$,
\[
 \frac1n\sum_{i=1}^n\varphi(\sqrt n\,x_i)
 \ \longrightarrow\ \E\varphi(Y)
 \quad\text{in probability}.
\]
With $a,v$ as in~\eqref{eq:K}, the total cost satisfies
\[
 L_n-\lambda\sqrt n\ \Longrightarrow\
 \mathcal N\left(\frac{a}{1+v},\,\frac{v}{1+v}\right).
\]
The first two moments converge as well. The limiting variance is strictly
positive.
\end{corollary}

\begin{proof}
The conditional density of the tour-edge vector on $[0,1]^n$ is
$P(x)/P_n$. For a function $f_n$ of $y=\sqrt n\,x$ that is bounded
uniformly in $n$, its conditional expectation is
\[
 K_0^{-1}\E_{\nu^{\otimes n}}[f_n(y)\Ind_{E_n}e^{V_n}]+o(1).
\]
Indeed, the expansion on $E_n$ is uniform and the complement is negligible
by Lemma~\ref{lem:tails}. Under the product law, the empirical average in
the statement converges by the law of large numbers. Take $f_n$ to be the
indicator of a fixed deviation. The Cauchy--Schwarz inequality and the
second moment bound in Lemma~\ref{lem:tails} transfer the conclusion to
the conditional law.

For the total cost, observe that $L_n-\lambda\sqrt n=G_n$. Take $f_n$ to
be a bounded continuous function of $G_n$. By the joint convergence in the
proof of Theorem~\ref{th:main}, the limiting law is that of $G$ weighted
proportionally to $e^{H-G^2/2}$. The factor $e^H$ changes the law of $G$
to $\mathcal N(a,v)$. Multiplying by $e^{-G^2/2}$ and completing the square
gives the asserted Gaussian law. Here $v=\Var Y>0$.

For convergence of the moments, observe that $|G_n|\le 2n$ on the original
domain of integration. The contribution of $E_n^c$ to the conditional
fourth moment is $O(n^4 n^{-11/2})$ by Lemma~\ref{lem:tails}
and~\eqref{eq:prob}. By the uniform expansion~\eqref{eq:expect}, the
contribution of $E_n$ is at most a constant times
\[
 \left(\E_{\nu^{\otimes n}} G_n^8\right)^{1/2}
 \left(\E_{\nu^{\otimes n}}[\Ind_{E_n}e^{2V_n}]\right)^{1/2}.
\]
The second factor is bounded by Lemma~\ref{lem:tails}. For the first, only
terms in which every index occurs at least twice contribute to the
expansion of the eighth moment, giving $O(n^4)$ terms before
normalization. This proves uniform integrability of the conditional
squares.
\end{proof}

\paragraph{Scope of the conditioning.}
One can also draw a tour uniformly and independently of the edge costs,
then condition on its local optimality. By symmetry this gives the same
cost law as in Corollary~\ref{cor:cost}. The resulting distribution
weights each instance in proportion to $N_n$. Drawing an ordinary instance
first and then selecting one of its local optima uniformly uses different
weights. Our results give neither a concentration theorem for $N_n$ nor a
cost law for a particular pivot rule. They also rely on the independence
of the chord costs after conditioning, which need not hold for Euclidean
distances.

\section{Other edge-cost distributions}\label{sec:general}

The exponential rate in Theorem~\ref{th:main} persists for cost
distributions that place a comparable amount of mass near their lower
endpoint. Adding a constant to every edge cost, or multiplying all costs
by a positive constant, leaves every comparison unchanged. We may
therefore take the lower endpoint to be zero.

\begin{theorem}[Universality of the rate]\label{th:other}
Let the edge costs be independent with a common distribution function $F$
on $[0,\infty)$ such that
\[
 F(t)\sim ct\quad(t\downarrow0),\qquad 0<c<\infty.
\]
If $N_n^F$ counts the tours that admit no strictly improving two-edge
exchange, then
\[
 \lim_{n\to\infty}
 \left(\frac{\E N_n^F}{\sqrt{n!}}\right)^{1/n}=\gamma .
\]
In particular, the conclusion holds for a density that is continuous and
positive at zero.
\end{theorem}

\begin{proof}
Assign independent uniform variables to all edges and apply the quantile
map $q(u)=c\inf\{t:F(t)\ge u\}$ for $0<u<1$. This realizes the law scaled
by $c$. Bounding $F$ between two linear functions near zero and inverting
gives $q(u)/u\to1$. Fix $0<\delta<1/2$, put $r=(1-\delta)/(1+\delta)$ and
choose $0<\tau\le10^{-4}$ small enough that
\[
       (1-\delta)u\le q(u)\le(1+\delta)u
       \quad\text{for }0<u\le 2\tau/r<1 .
\]
Let $P^F(x)$ be the conditional avoidance probability for the transformed
costs given the uniform tour variables $x$. We compare it with $P$ from
both sides.

\emph{Upper bound.}
For every $x\in(0,1)^n$,
\[
 P^F(x)\le P\big(r(x\wedge\tau)\big).
\]
Indeed, suppose that two uniform chord costs have a sum below the capped
threshold on the right. Both are then at most $2\tau$, so their
transformed sum is strictly less than $(1-\delta)$ times the sum of the
two capped tour variables. By monotonicity of $q$, the exchange also
improves the transformed tour.

\emph{Lower bound.}
Conversely, for $x\in(0,\tau]^n$,
\[
 P^F(x)\ge P(x/r).
\]
To see this, suppose that two uniform chord costs have a sum of at least
$(x_i+x_j)/r$. Then their transformed sum is at least
$(1+\delta)(x_i+x_j)$. When both chord costs are at most $2\tau/r$, this
follows from the lower bound on $q$. If one of them is larger, that chord
alone gives the required bound by monotonicity.

\emph{Integration.}
Integrate these comparisons, substituting $z=x/r$ in the lower bound and
$z=rx$ in the upper bound. In rescaled variables the set $E_n$ requires
$z_i\le M_n/\sqrt n\le\tau/r$ for large $n$, so
\[
 r^n P_n(E_n)\le \int_{[0,1]^n}P^F(x)\dd x
 \le r^{-n}\int_{[0,1]^n} P(z\wedge r\tau)\dd z .
\]
In the last integral the cap is inactive on $E_n$ for large $n$. The
contribution of $E_n^c$ is $o(P_n)$ by Theorem~\ref{th:main} and
Lemma~\ref{lem:tails} with cap $r\tau$. Also $P_n(E_n)\sim P_n$.
Multiplying by $(n-1)!/2$, taking normalized $n$th roots and letting
$\delta\downarrow0$ proves the theorem.
\end{proof}

\paragraph{Why the $\sqrt n$ correction may depend on the distribution.}
Suppose that $F$ has a density $f$ near zero with $f(0)=c>0$ and a finite
right derivative. Multiplying every cost by $c$ gives the local density
$f_*(z)=1+\alpha z+o(z)$, where $\alpha=f'_+(0)/c^2$. Consider two tour
edges of total rescaled cost $s$, and let $Z_1,Z_2$ be independent rescaled
chord costs. The probability of an improvement is
\[
 \Prob(Z_1+Z_2<s)=\int_0^s\!\int_0^{s-u}f_*(u)f_*(v)\dd v\dd u
 =\frac{s^2}{2}+\frac{\alpha s^3}{3}+o(s^3).
\]
For $s$ of order $n^{-1/2}$, the quadratic term contributes on the scale
$n$ across the $n(n-3)/2$ tests. The cubic correction accumulates on the
scale $\sqrt n$, which disappears when we take $n$th roots. Two adjacent
tests involve three chords, so their leading cubic term depends only on
$f_*(0)=1$. The slope also enters through the $n$ tour edges, whose log
density at costs $y_i/\sqrt n$ has first-order term
$\alpha\sum_i y_i/\sqrt n$. Formally averaging under the tilted
law~\eqref{eq:law} then predicts the following coefficient of $\sqrt n$ in
$\log\E N_n^F$:
\[
 b+\alpha\left(\E Y-\frac{\E S^3}{6}\right)
 = b-\frac{\alpha\lambda}{3}\Var(Y).
\]
The two terms in parentheses come from the tour densities and from the
avoidance of improvements, respectively. The identity follows by
integration by parts in~\eqref{eq:law}. A proof of this prediction would
have to control the error after integration over the tour costs.
Theorem~\ref{th:other} establishes only the exponential rate $\gamma$.

\section{Numerical values and a finite-size check}\label{sec:numbers}

Theorem~\ref{th:main} gives explicit constants but no rate of convergence.
We first evaluate the constants by numerical integration. We then estimate
$P_n$ by simulation to see how close the asymptotic formula is at moderate
$n$.

\subsection{Evaluating the constants}

The expectations that define $K_0$ reduce to low-dimensional integrals.
For a random variable $X$ put $B_X(t)=\E(X-t)_+$. Convolution
in~\eqref{eq:law} gives the density of $S$ on $s>0$ as
\[
 f_S(s)=\sqrt\pi\,I(\lambda)^{-2}e^{-s^2/4-\lambda s}
                  \operatorname{erf}(s/2).
\]
For $t\ge0$, integration by parts gives
$B_Y(t)=\nu(t)-(t+\lambda)\Prob(Y>t)$. For $t<0$ we have
$B_Y(t)=\lambda-t$. By independence and Tonelli's theorem,
\begin{align*}
 \E k(S_1,S_2,S_3)
   &=\int_0^\infty\!\int_0^\infty B_S(t)B_S(u)\Prob(S\ge t+u)\dd u\dd t,\\
 g(y,z)&=\int_0^\infty B_Y(t-y)B_Y(t-z)\dd t-2b .
\end{align*}
Set $\bar g(y)=\E g(y,Y_1)$. The integral for $\bar g$ is the one for $g$
with $B_Y(t-z)$ replaced by $B_S(t)$. Conditioning on the variable shared
by consecutive blocks gives
\[
 a=2\E[(Y-\lambda)\bar g(Y)],\qquad
 w=\E g(Y_1,Y_2)^2+2\E\bar g(Y)^2.
\]
Because the tails are Gaussian, the integrals can be truncated early. We
integrated up to $30$, split the last integral for $g$ at $y,z$, and
integrated $g^2$ over $y\le z$ by symmetry. Gauss--Legendre rules of
orders $64$ and $96$ agree to the displayed precision on the following
values.
\[
\begin{array}{lll}
 D\approx1.62545211,& W\approx1.30960303,& v\approx0.25090421,\\
 a\approx0.42069626,& w\approx0.79257842,& b\approx0.35062859 .
\end{array}
\]
Substitution in~\eqref{eq:K} gives $K_0\approx1.69801852$, and
then~\eqref{eq:main} gives $K\approx1.34417989$. We use these
approximations only for the numerical comparisons.

\subsection{Sampling a fixed tour and its chords}

We estimate the ratio $P_n/(K_0R_n)$, which tends to one by
Theorem~\ref{th:main}, and the conditional mean of $G_n=L_n-\lambda\sqrt n$
in Corollary~\ref{cor:cost}. The estimator uses the original comparison
for every chord pair and does not rely on the small-threshold expansion.
To sample the tour variables, let $d_n=1+1/(2\sqrt n)$ and give each $x_i$
the proposal density
\[
  f_n(x)\ \propto\ \nu(\sqrt n\,x/d_n),\qquad 0<x<1 .
\]
The slight dilation puts more weight on large tour costs at the sample
sizes in the table.

Given $x$, consider one orbit with $m$ tests $u_i+u_{i+1}\ge s_i$, using
indices $0,\ldots,m-1$ cyclically. Let $q_i(u)=\min(1,(1-s_i+u)_+)$ be the
length available to the next chord. Draw $u_0,\ldots,u_{m-2}$ successively
with conditional densities
\[
 p_i(u)=\frac{\Ind_{\{l_i\le u\le1\}}q_i(u)}
                    {\int_{l_i}^1q_i(z)\dd z},
 \qquad l_0=0,\quad l_i=(s_{i-1}-u_{i-1})_+\quad(i>0).
\]
A zero normalizer gives weight zero. Integrating the last chord exactly
gives the orbit weight
\[
 Z=\frac{[1-\max\{0,s_{m-2}-u_{m-2},s_{m-1}-u_0\}]_+}
          {\prod_{i=0}^{m-2}p_i(u_i)}.
\]
Up to null sets the proposal covers all feasible paths, so $\E[Z\mid x]$
is the exact orbit probability. Also $Z\le1$, since each normalizer after
the first is at most $q_{i-1}(u_{i-1})$ and the last available length is
at most $q_{m-2}(u_{m-2})$. The orbits $\cO$ are independent given $x$, so
the weight
\[
       B=\frac{\prod_{\cO} Z_{\cO}}
                   {K_0 R_n\prod_{i=1}^n f_n(x_i)}
\]
has expectation $P_n/(K_0R_n)$, while $\E(BG_n)/\E B$ is the desired
conditional mean. For fixed $n$ the weight is bounded, since $f_n$ is
bounded away from zero on $(0,1)$.

\begin{table}[htbp]
\centering
\caption{Finite-size estimates of the ratio $P_n/(K_0R_n)$ and of the
conditional mean of $G_n$. Each entry gives the estimate $\pm$ one
standard error from $10^6$ independent replicates.}
\label{tab:mc}
\small
\renewcommand{\arraystretch}{1.10}
\begin{tabular*}{\linewidth}{@{\extracolsep{\fill}}rcc@{}}
\toprule
$n$ & $P_n/(K_0R_n)$ & $\E[G_n\mid\text{tour is 2-optimal}]$\\
\midrule
 9 & $1.18124\pm0.00075$ & $0.32678\pm0.00059$\\
16 & $1.08791\pm0.00067$ & $0.31089\pm0.00056$\\
32 & $1.05559\pm0.00059$ & $0.31842\pm0.00053$\\
64 & $1.03751\pm0.00053$ & $0.32532\pm0.00051$\\
\midrule
Limit & $1$ & $a/(1+v)\approx0.33631$\\
\bottomrule
\end{tabular*}
\end{table}

Table~\ref{tab:mc} reports $\bar B$ and $\widehat m=\overline{BG_n}/\bar B$.
Their standard errors are the sample standard deviations of $B$ and
$B(G_n-\widehat m)/\bar B$, respectively, divided by $10^3$. The ratio
estimator $\widehat m$ is consistent but may have finite-sample bias, and
its standard error uses the delta method. At $n=9$ we obtain
$\E N_9\approx5.1457\pm0.0033$ by~\eqref{eq:count}. At $n=64$ the ratio
still exceeds one by about $4\%$.

\FloatBarrier

\section*{Statement on AI use}
OpenAI ChatGPT and Codex (GPT-6) assisted with the extension to other laws, the numerical code, literature
searches and writing. The author is responsible for all claims, proofs and
references.

\end{document}